\documentclass[12pt, reqno]{amsart}
\usepackage{amsmath,amssymb,amsthm}
\usepackage{color}
\usepackage[colorlinks, linkcolor=red, citecolor=blue, urlcolor=blue, hypertexnames=false]{hyperref}

\allowdisplaybreaks[2]

\newtheorem{lemma}{Lemma}[section]
\newtheorem{proposition}{Proposition}[section]

\newtheorem{theorem}{Theorem}[section]
\newtheorem{example}{Example}[section]

\theoremstyle{definition}

\theoremstyle{remark}

\theoremstyle{remark}
\newtheorem{remark}{Remark}[section]
\numberwithin{equation}{section}

\newcommand{\Z}{{\mathbb Z}}
\newcommand{\R}{{\mathbb R}}
\definecolor{blu}{rgb}{0,0,1}

\title[Sign and Energy of Ground States on Graphs]{Sign and Energy of Ground States for Nonlinear
Schr\"odinger Equations on Locally Finite Graphs}

\author[Tingjian Luo]{Tingjian Luo}
\address{Tingjian Luo
\newline\indent
School of Mathematics and Information Sciences,
\newline\indent
Guangzhou University, Guangzhou, China}
\email{luotj@gzhu.edu.cn}

\author[Yongqiang Wei]{Yongqiang Wei}
\address{Yongqiang Wei
\newline\indent
School of Mathematics and Information Sciences,
\newline\indent
Guangzhou University, Guangzhou, China}
\email{}
\author[Zhan Zhou]{Zhan Zhou}
\address{Zhan Zhou
\newline\indent
School of Mathematics and Information Sciences,
\newline\indent
Guangzhou University, Guangzhou, China}
\email{zzhou@gzhu.edu.cn}

\newcommand{\ls}{\lambda_*}
\newcommand{\dd}{\,d\mu}
\newcommand{\dn}{\,d\nu}

\newcommand{\Neh}{\mathcal N_\lambda}
\newcommand{\E}{\mathcal E}
\newcommand{\intV}{\int_V}
\newcommand{\norm}[1]{\left\|#1\right\|}

\begin{document}
\begin{abstract}
We study the existence, sign and energy of ground states for
the nonlinear Schr\"odinger equation
\[
 -\Delta u+\lambda A(x)u=K(x)f(u)\qquad (\lambda>0)
\]
on an infinite connected locally finite weighted graph, where
$A$ changes sign and may vanish at infinity. Under suitable
assumptions on $A$, $K$ and $f$, we prove that a ground state
exists for every $\lambda>0$. There is a threshold $\lambda_*\geq0$
such that every ground state has one sign for $0<\lambda<\lambda_*$,
whereas every nonzero weak solution changes sign for
$\lambda\geq\lambda_*$. We also show that
\[
 \lambda_*>0 \quad\Longleftrightarrow\quad
 \intV A^+\dd>\intV A^-\dd.
\]
If $\lambda_*>0$, the ground-state energy has a jump discontinuity
at $\lambda_*$. For $0<\lambda<\lambda_*$, we also obtain a
least-energy sign-changing solution whose energy exceeds twice
the ground-state energy. Since the potential $A$ may vanish
at infinity, functions of finite energy need not belong to
$L^2(V,d\mu)$. Nevertheless, under additional assumptions on
the potential and the weighted graph, we establish sharp
weighted $L^2$ estimates for all weak solutions.
\end{abstract}

\maketitle

\section{Introduction}
We consider the nonlinear Schr\"odinger equation
\begin{equation}\label{eq:main}
 -\Delta u+\lambda A(x)u=K(x)f(u),\qquad x\in V,
\end{equation}
on an infinite connected locally finite weighted graph $G:=(V,E)$,
where $\lambda>0$, $K>0$, and $A$ changes sign and may vanish at
infinity. We ask for which values of $\lambda$
a ground state exists and whether it may change sign.

On finite graphs and on bounded domains in locally finite graphs,
the energy space is finite-dimensional (see \cite{GLYdomain,IJM}).
On infinite graphs, a positive lower bound on the linear potential
ensures that every function of finite energy belongs to $L^2(V,d\mu)$.
This is the case in the work of Grigor'yan, Lin and Yang \cite{GLY}
and of Zhang and Zhao \cite{ZZ}, as well as in the recent work of
Luo and Wei \cite{LW} on biharmonic equations. For logarithmic
Schr\"odinger equations with sign-changing potentials or potential
wells, see \cite{CRWY,CWY}.

In $\R^N$, $N\geq3$, Wang and Zhou \cite[Theorems~1.2 and~1.5]{WZ}
studied the analogue of \eqref{eq:main} with a sign-changing potential
that may vanish at infinity. For power nonlinearities and sufficiently
large $\lambda$, they obtained a sign-changing ground state whose
energy exceeds the usual Nehari infimum. Wu, Huang and Liu \cite{WHL}
obtained a positive ground state and a least-energy sign-changing
solution for small $\lambda$. Xue, Han and Guo \cite{XHG} treated
more general nonlinearities for large $\lambda$.

For \eqref{eq:main} on $G$, we obtain a ground state for every
$\lambda>0$. We show that a single threshold, depending only on $A$
and $G$, separates the range in which every ground state has one sign
from the range in which every nonzero weak solution changes sign. If positive,
this threshold also marks a jump in the ground-state energy.

\medskip
\noindent\textit{Notation and assumptions.}
Let $\mu(x)\geq\mu_{\min}>0$ for $x\in V$ and
$\omega_{xy}=\omega_{yx}>0$ for $x\sim y$.
We write $\intV u\dd:=\sum_{x\in V}\mu(x)u(x)$ and set
\[
 \Delta u(x):=\frac1{\mu(x)}\sum_{y\sim x}\omega_{xy}(u(y)-u(x)),
 \qquad
 \E(u):=\sum_{\{x,y\}\in E}\omega_{xy}|u(x)-u(y)|^2,
\]
where each edge is counted once. We use the notation
\[
 (\nabla u\nabla v)(x):=\frac1{2\mu(x)}
 \sum_{y\sim x}\omega_{xy}(u(y)-u(x))(v(y)-v(x)),
 \qquad |\nabla u|^2:=\nabla u\nabla u,
\]
so that $\E(u)=\intV |\nabla u|^2\dd$. Fix $x_0\in V$ and let
$|x|:=d(x,x_0)$ be the combinatorial distance. Each ball
$B_L:=\{x\in V:|x|\leq L\}$ is finite.

Write $A^\pm:=\max\{\pm A,0\}$. We assume that
\begin{itemize}
  \setlength{\itemsep}{4pt plus 1pt minus 2pt}
  \setlength{\abovedisplayskip}{6pt}
  \setlength{\belowdisplayskip}{3pt}
  \setlength{\abovedisplayshortskip}{4pt}
  \setlength{\belowdisplayshortskip}{3pt}

  \item[($A_1$)] $\Omega:=\{x\in V:A(x)<0\}\ne\varnothing$.

  \item[($A_2$)] For some $c_1,c_2,R_0,\alpha>0$,
  \[
    \frac{c_1}{1+|x|^\alpha}\leq A(x)\leq c_2,
    \qquad |x|\geq R_0.
  \]

  \item[(K)] For some $k>0$ and $\beta>\alpha p/2$, with $p$ as in ($f_4$),
  \[
    0<K(x)\leq\frac{k}{1+|x|^\beta},
    \qquad x\in V.
  \]

  \item[($f_1$)] $f\in C(\mathbb R)$.

  \item[($f_2$)] $\displaystyle\lim_{|s|\to\infty} f(s)/s=+\infty$.

  \item[($f_3$)] $f(s)/s$ is strictly increasing on $(0,\infty)$
  and strictly decreasing on $(-\infty,0)$.

  \item[($f_4$)] There exists $p>2$ such that for every $\varepsilon>0$
  there is $C_\varepsilon>0$ with
  \[
    |f(s)|\leq\varepsilon |s|+C_\varepsilon |s|^{p-1},
    \qquad s\in\mathbb R.
  \]
\end{itemize}
By ($f_4$), $f(s)/s\to0$ as $s\to0$. Set
\begin{equation}\label{eq:Fh}
 F(s):=\int_0^s f(r)\,dr,\qquad
 h(s):=\begin{cases}f(s)/s,&s\ne0,\\0,&s=0.\end{cases}
\end{equation}
Then $h$ is continuous and $t\mapsto h(t\xi)$ is strictly increasing
for $t>0$ whenever $\xi\ne0$. Since $F(s)/s^2=\int_0^1 th(ts)\,dt$
for $s\ne0$, we have
\[
 0<F(s)<\tfrac12 sf(s)\quad(s\ne0),\qquad
 \lim_{|s|\to\infty}F(s)/s^2=+\infty.
\]

We work in the Hilbert space (see Lemma~\ref{lem:anchor})
\begin{equation}\label{eq:space}
 H:=\{u:V\to\R:\norm u_H<\infty\},\qquad
 \norm u_H^2:=\E(u)+\intV A^+u^2\dd,
\end{equation}
with inner product $(u,v)_H:=\intV(\nabla u\nabla v+A^+uv)\dd$.
Although $H$ need not embed into $L^2(V,d\mu)$, the decay of $K$
relative to $A^+$ gives compact embeddings into $L^q(V,K\,d\mu)$
for $q\in\{2,p\}$ (Lemma~\ref{lem:embed}). Define
\begin{equation}\label{eq:Q}
 Q_\lambda(u):=\E(u)+\lambda\intV Au^2\dd,\qquad
 J_\lambda(u):=\tfrac12 Q_\lambda(u)-\intV KF(u)\dd.
\end{equation}
A weak solution of \eqref{eq:main} is a critical point $u\in H$
of $J_\lambda$, that is,
\[
 \intV(\nabla u\nabla\varphi+\lambda Au\varphi)\dd
 =\intV Kf(u)\varphi\dd,\qquad \varphi\in H.
\]
By local finiteness, $\chi_z:=\mathbf1_{\{z\}}\in H$ for each $z\in V$.
Testing with $\chi_z$ gives \eqref{eq:main} pointwise at $z$.
Throughout, $\ker(-\Delta+\lambda A)$ denotes the space of weak
solutions in $H$ of $-\Delta u+\lambda Au=0$.

\medskip
\noindent\textit{Main results.}
We say that $Q_\lambda$ is coercive on $H$ if there exists
$\delta_\lambda>0$ such that
\begin{equation}\label{eq:coercive}
 Q_\lambda(u)\geq\delta_\lambda\norm u_H^2,\qquad u\in H.
\end{equation}
Coercivity makes the origin a strict local minimizer of $J_\lambda$
and allows us to seek ground states on the usual Nehari manifold.
Since $A$ changes sign, we first determine when \eqref{eq:coercive}
holds. Set
\begin{equation}\label{eq:threshold}
 \ls:=\inf_{\substack{v\in H\\\intV Av^2\dd<0}}
 \frac{\E(v)}{-\intV Av^2\dd}.
\end{equation}

\begin{theorem}\label{thm:threshold}
Assume ($A_1$) and ($A_2$). Then $0\leq\ls<\infty$ and the following hold.
\begin{itemize}
\item[(i)] For any $\lambda>0$, the following statements
are equivalent:
\begin{itemize}
\item[(a)] $Q_\lambda$ is coercive on $H$;
\item[(b)] $Q_\lambda(u)>0$ for all $u\in H\setminus\{0\}$;
\item[(c)] $0<\lambda<\lambda_*$.
\end{itemize}
Moreover, $\lambda_*>0$ if and only if
\begin{equation}\label{eq:mass}
 \intV A^+\dd>\intV A^-\dd,
\end{equation}
where the left-hand side may be infinite.
\item[(ii)] If $\ls>0$, then $Q_{\ls}$ is nonnegative on $H$ and
\begin{equation}\label{eq:principal}
 \ls=\min_{\substack{v\in H\\\intV Av^2\dd=-1}}\E(v).
\end{equation}
Moreover, $\ls$ is the smallest $\lambda>0$ for which
$-\Delta\phi+\lambda A\phi=0$ has a nonzero weak solution in $H$, and
\[
 \ker(-\Delta+\ls A)=\operatorname{span}\{\phi_*\},
 \qquad \phi_*>0\ \text{on }V.
\]
\item[(iii)] For every $\lambda>\ls$, $Q_\lambda$ is indefinite on $H$.
\end{itemize}
\end{theorem}

\begin{remark}
In the Euclidean setting of Wang and Zhou \cite{WZ}, H\"older's
and Sobolev's inequalities give $\ls\geq S/\norm{A^-}_{N/2}>0$
when $0\ne A^-\in L^{N/2}(\R^N)$, $N\geq3$, where $S$ is the best
Sobolev constant. On $G$, if $\intV A^+\dd<\intV A^-\dd$, then $\mathbf1\in H$
and $\E(\mathbf1)=0$, so $\ls=0$ by \eqref{eq:threshold}.
In contrast, $D^{1,2}(\R^N)$ contains no nonzero constants.
\end{remark}

A \emph{ground state} is a nonzero weak solution of least energy
among all nonzero weak solutions in $H$. To compare its energy
with the infimum on the usual Nehari manifold, set
\[
 \begin{aligned}
 m_\lambda&:=\inf\{J_\lambda(u):u\in H\setminus\{0\},\ J_\lambda'(u)=0\},\\
 d_\lambda&:=\inf_{u\in\Neh}J_\lambda(u),\qquad
 \Neh:=\{u\in H\setminus\{0\}:J_\lambda'(u)[u]=0\}.
 \end{aligned}
\]
Every nonzero weak solution belongs to $\Neh$, so $d_\lambda\leq m_\lambda$.

\begin{theorem}\label{thm:main}
Assume ($A_1$), ($A_2$), (K), and ($f_1$)--($f_4$).
For every $\lambda>0$, \eqref{eq:main} admits a ground state in $H$
and $m_\lambda>0$. Moreover,
\[
 d_\lambda=\begin{cases}
 m_\lambda,&0<\lambda<\ls,\\
 0,&\lambda\ge\ls.
 \end{cases}
\]
The infimum $d_\lambda$ is attained \textbf{if and only if} $0<\lambda<\ls$.
\end{theorem}

\begin{remark}
Thus minimization on $\Neh$ yields a ground state precisely when
$Q_\lambda$ is coercive. When $\lambda>0$ and $\lambda\geq\ls$,
we use the generalized Nehari method of Pankov \cite{Pankov}
and Szulkin and Weth \cite{SW} (see also \cite{NehariGraphs,Xu}
for graphs). Since $A^-$ has finite support, we can enlarge each
ray by a finite-dimensional subspace that contains the kernel
and on which $Q_\lambda$ is nonpositive.
\end{remark}

To determine whether a ground state can change sign, we compare
$m_\lambda$ with the least energy of a sign-changing solution.

\begin{theorem}\label{thm:nodal}
Under the assumptions of Theorem~\ref{thm:main}, the following hold.
\begin{itemize}
\item[(i)] If $0<\lambda<\ls$, every ground state is strictly
positive or strictly negative on $V$. If $f$ is odd, there are
ground states of both signs. Moreover, there exists a sign-changing
solution $u_*$ such that
\[
 J_\lambda(u_*)=\min\{J_\lambda(u):u\in H,\ J_\lambda'(u)=0,\
                u\text{ changes sign}\}>2m_\lambda .
\]
\item[(ii)] If $\lambda>0$ and $\lambda\ge\ls$, every nonzero weak
solution changes sign. In particular, the least energy of a
sign-changing solution equals $m_\lambda$.
\end{itemize}
\end{theorem}

\begin{remark}
For a sign-changing solution $u$, put $u^+:=\max\{u,0\}$ and
$u^-:=\min\{u,0\}$. Our conventions give $u^-\leq0$ and $A^-\geq0$.
In the Euclidean case, the gradients of $u^+$ and $u^-$ are orthogonal
almost everywhere. On a graph, an edge joining
vertices of opposite signs contributes to
$C:=\intV\nabla u^+\nabla u^-\dd\geq0$. Thus
$J_\lambda'(u^\pm)[u^\pm]=-C$ and $u^\pm$ need not belong to $\Neh$.

For $0<\lambda<\ls$, choose $s,t>0$ with $su^+,tu^-\in\Neh$.
Following \cite[Lemmas~3.1, 3.2 and~3.7]{CRWY}, we maximize over both
scalings. By Lemma~\ref{lem:nodalfiber} and Theorem~\ref{thm:main},
\[
 J_\lambda(u)=\max_{a,b\geq0}J_\lambda(au^++bu^-)
 \geq J_\lambda(su^+)+J_\lambda(tu^-)+stC\geq2m_\lambda.
\]
Connectedness rules out equality even when $C=0$.
\end{remark}

When $\ls>0$, the transition from one-signed to sign-changing ground
states coincides with a jump in energy.

\begin{theorem}\label{thm:jump}
Under the assumptions of Theorem~\ref{thm:main}, suppose that
$\ls>0$. Then
\begin{equation}\label{eq:jump}
 \lim_{\lambda\uparrow\ls}m_\lambda=0
     <m_{\ls}=\lim_{\lambda\downarrow\ls}m_\lambda .
\end{equation}
\end{theorem}

\begin{remark}
Normalize $\phi_*$ by $\intV A\phi_*^2\dd=-1$. Since
$Q_\lambda(\phi_*)=\ls-\lambda$, the maximum of $J_\lambda$ along
this ray tends to zero as $\lambda\uparrow\ls$. At $\ls$ the ray
no longer meets $\mathcal N_{\ls}$, since
$J_{\ls}'(t\phi_*)[t\phi_*]<0$ for $t>0$. By Theorems~\ref{thm:main}
and~\ref{thm:jump}, $d_\lambda$ is continuous at $\ls$ with
$d_{\ls}=0$, while the generalized Nehari minimum $m_{\ls}$ is positive.
\end{remark}

Finally, we want to know whether all weak solutions have finite mass or not. When $\intV A^+\dd<\infty$,
the constant function $\mathbf1$ belongs to $H$ but has infinite mass
since $\mu\geq\mu_{\min}>0$ and $V$ is infinite. The next result uses the equation to recover $L^2$ integrability.

\begin{theorem}\label{thm:decay}
Assume ($A_1$), ($A_2$), (K), and ($f_1$)--($f_4$).
Suppose further that $0<\alpha<2$ in ($A_2$) and that
\[
 \sup_{x\in V}\frac{1}{\mu(x)}
 \sum_{y\sim x}\omega_{xy}<+\infty.
\]
Then for any $\lambda>0$, every weak solution
$u_\lambda\in H$ of \eqref{eq:main} satisfies
\[
 \sum_{x\in V}\mu(x)(1+|x|)^\ell
 |u_\lambda(x)|^2<+\infty,
 \qquad \forall\,\ell\geq0.
\]
In particular, $u_\lambda\in L^2(V,d\mu)$ and
\[
 \lim_{|x|\to+\infty}|x|^k|u_\lambda(x)|=0,
 \qquad \forall\,k>0.
\]
\end{theorem}

\begin{remark}
The weight in the proof produces an error of order $(1+|x|)^{-2}$,
which the potential absorbs at infinity when $\alpha<2$.
Example~\ref{ex:endpoint} shows that even $L^2$ integrability may
fail for $\alpha\geq2$.
\end{remark}

The rest of the paper is organized as follows.
Section~\ref{sec:threshold} establishes the compact embeddings and proves
Theorem~\ref{thm:threshold}. Section~\ref{sec:ground} proves Theorem~\ref{thm:main}
by the generalized Nehari method. Section~\ref{sec:sign} treats the sign and energy
of ground states, and Section~\ref{sec:decay} proves the decay estimates and their
sharpness.

\section{Functional setting and characterization of the threshold}\label{sec:threshold}

\begin{lemma}\label{lem:anchor}
The space $H$ is a Hilbert space. For every $L>0$ there exists
$C_L>0$ such that
\begin{equation}\label{eq:anchor}
 \max_{x\in B_L}|u(x)|\le C_L\norm{u}_H,\qquad \forall u\in H.
\end{equation}
In particular, $\intV A^-u^2\dd\le C\norm{u}_H^2$.
\end{lemma}
\begin{proof}
Fix $y\in V$ with $A(y)>0$. For any $x\in V$, let
$P_{xy}$ be a simple path joining $x$ to $y$.
By the Cauchy--Schwarz inequality, we have
\begin{align*}
 |u(x)-u(y)|^2
 &\leq\left(\sum_{\{z,w\}\in P_{xy}}
 \frac{1}{\omega_{zw}}\right)
 \left(\sum_{\{z,w\}\in P_{xy}}
 \omega_{zw}|u(z)-u(w)|^2\right)\\
 &\leq\mathcal E(u)
 \sum_{\{z,w\}\in P_{xy}}\frac{1}{\omega_{zw}}.
\end{align*}
On the other hand, since $A(y)>0$, we have
\[
 |u(y)|^2\leq\frac{1}{\mu(y)A(y)}
 \intV A^+u^2\dd.
\]
Combining the above two inequalities, we obtain
\[
 |u(x)|\leq |u(x)-u(y)|+|u(y)|
 \leq C_x\|u\|_H.
\]
Since $B_L$ and $\Omega$ are finite, both estimates
in the lemma follow. In particular, $\|\cdot\|_H$
is a norm.

Let $(u_n)$ be a Cauchy sequence in $H$.
For any fixed $x\in V$, we have
\[
 |u_n(x)-u_m(x)|\leq C_x\|u_n-u_m\|_H\to0
 \quad\text{as }n,m\to\infty.
\]
Thus there exists a function $u:V\to\R$ such that
$u_n(x)\to u(x)$ for all $x\in V$.
By Fatou's lemma, we obtain
\[
 \|u_n-u\|_H^2
 \leq\liminf_{k\to\infty}\|u_n-u_k\|_H^2
 \to0\quad\text{as }n\to\infty.
\]
Hence $u\in H$ and $H$ is complete.
\end{proof}

In what follows we write $d\nu:=K\,d\mu$ and
$\norm{\cdot}_{q,\nu}:=\norm{\cdot}_{L^q(V,d\nu)}$.

\begin{lemma}\label{lem:embed}
The embeddings $H\hookrightarrow L^q(V,d\nu)$ are continuous and
compact for $q\in\{2,p\}$.
\end{lemma}
\begin{proof}
For $L>\max\{R_0,1\}$, ($A_2$) and (K) give
\[
 \eta_q(L):=\sup_{|x|>L}\frac{K(x)}{A(x)^{q/2}}
 \le C L^{\alpha q/2-\beta}\to0  \quad(L\to\infty).
\]
Setting $\xi_x:=\mu(x)A^+(x)|u(x)|^2$, we obtain
\begin{align}
 \int_{V\setminus B_L}|u|^q\dn
 &\le\eta_q(L)\mu_{\min}^{1-q/2}\sum_{|x|>L}\xi_x^{q/2}\notag\\
 &\le\eta_q(L)\mu_{\min}^{1-q/2}\norm{u}_H^q.\label{eq:tail}
\end{align}
By \eqref{eq:anchor}, the integral over $B_L$ is bounded by
$\nu(B_L)C_L^q\norm{u}_H^q$. This proves continuity. To prove compactness, let
$u_n\rightharpoonup u$ in $H$. By Lemma~\ref{lem:anchor},
$u_n(x)\to u(x)$ for every $x\in V$. Since $B_L$ is finite,
we have
\[
 \int_{B_L}|u_n-u|^q\dn
 =\sum_{x\in B_L}\mu(x)K(x)|u_n(x)-u(x)|^q
 \to0\quad\text{as }n\to\infty.
\]
Hence, by \eqref{eq:tail},
\begin{align*}
 \limsup_{n\to\infty}\norm{u_n-u}_{q,\nu}^q
 &=\limsup_{n\to\infty}
 \int_{V\setminus B_L}|u_n-u|^q\dn\\
 &\leq\eta_q(L)\mu_{\min}^{1-q/2}
 \sup_n\norm{u_n-u}_H^q
 \to0\quad\text{as }L\to\infty.
\end{align*}
This completes the proof.
\end{proof}

\begin{lemma}\label{lem:nonlin}
Let $I(u):=\intV F(u)\dn$. Then $I,J_\lambda\in C^1(H,\R)$ and
\[
 J_\lambda'(u)[v]=B_\lambda(u,v)-\intV f(u)v\dn,\qquad
 B_\lambda(u,v):=\intV(\nabla u\nabla v+\lambda Auv)\dd .
\]
If $u_n\rightharpoonup u$ in $H$, then $I(u_n)\to I(u)$ and
$I'(u_n)\to I'(u)$ in $H^*$.
\end{lemma}
\begin{proof}
By ($f_4$) and Lemma~\ref{lem:embed},
\[
 |I(u)|\le C(\norm u_{2,\nu}^2+\norm u_{p,\nu}^p),\qquad
 |B_\lambda(u,v)|\le C_\lambda\norm u_H\norm v_H,
\]
where we also used Lemma~\ref{lem:anchor}. Put
$T(u)[v]:=\intV f(u)v\dn$. By H\"older's inequality,
for any $D\subset V$,
\[
 \int_D|f(u)v|\dn\le C\sum_{q\in\{2,p\}}
 \left(\int_D|u|^q\dn\right)^{(q-1)/q}
 \left(\int_D|v|^q\dn\right)^{1/q}.
\]
Thus $T(u)\in H^*$. Suppose that $u_n\rightharpoonup u$ in $H$.
Applying \eqref{eq:tail} on $V\setminus B_L$ and \eqref{eq:anchor}
on $B_L$, we obtain
\begin{align*}
 \norm{T(u_n)-T(u)}_{H^*}
 &\le C_L\sum_{x\in B_L}\mu(x)K(x)|f(u_n(x))-f(u(x))|\\
 &\quad+C\big(\eta_2(L)+\eta_p(L)\big)\to0
\end{align*}
as $n\to\infty$ and then $L\to\infty$. In particular, $T$ is continuous.
By the above H\"older estimate and Fubini's theorem, we have
\[
 I(u+v)-I(u)=\int_0^1 T(u+tv)[v]\,dt.
\]
Consequently,
\begin{align*}
 |I(u+v)-I(u)-T(u)[v]|\leq\|v\|_H\sup_{0\leq t\leq1}
 \|T(u+tv)-T(u)\|_{H^*}
 =o(\|v\|_H).
\end{align*}
Hence $I'=T$. Finally, Lemma~\ref{lem:embed} gives
\[
 |I(u_n)-I(u)|\le C\sum_{q\in\{2,p\}}
 (\norm{u_n}_{q,\nu}^{q-1}+\norm u_{q,\nu}^{q-1})
 \norm{u_n-u}_{q,\nu}\to0.\qedhere
\]
\end{proof}

The term involving $A^-$ has finite rank since $\Omega$ is finite.

\begin{lemma}\label{lem:split}
For every $\lambda>0$ there is a closed direct sum
$H=X_\lambda\oplus Y_\lambda$ with $\dim Y_\lambda\le|\Omega|$
and a constant $\gamma_\lambda>0$ such that
\begin{equation}\label{eq:split}
 \begin{gathered}
 B_\lambda(x,y)=0,\quad Q_\lambda(x)\ge\gamma_\lambda\norm x_H^2,
 \quad Q_\lambda(y)\le0\\
 \text{for all }x\in X_\lambda,\ y\in Y_\lambda .
 \end{gathered}
\end{equation}
In particular, strict positivity of $Q_\lambda$ on $H\setminus\{0\}$
implies \eqref{eq:coercive}.
\end{lemma}
\begin{proof}
For fixed $\lambda>0$, we endow $H$ with the inner product
\[
 (u,v)_\lambda:=\intV(\nabla u\nabla v+\lambda A^+uv)\dd.
\]
Clearly, the induced norm $\|\cdot\|_\lambda$ is equivalent to
$\|\cdot\|_H$, since
\[
 \min\{1,\lambda\}\|u\|_H^2
 \leq\|u\|_\lambda^2
 \leq\max\{1,\lambda\}\|u\|_H^2.
\]
By Lemma~\ref{lem:anchor} and the Riesz representation theorem,
there exists a bounded linear operator $S:H\to H$ such that
\[
 (Su,v)_\lambda
 =\lambda\sum_{z\in\Omega}\mu(z)A^-(z)u(z)v(z),
 \qquad \forall u,v\in H.
\]
Clearly, $S$ is self-adjoint and nonnegative. Moreover,
since $Su$ depends only on the values of $u$ on the finite
set $\Omega$, we have $\operatorname{rank}S\leq|\Omega|$.
Notice that
\[
 B_\lambda(u,v)=((\mathrm{Id}-S)u,v)_\lambda.
\]

Let $Y_\lambda$ be the direct sum
of the eigenspaces of $S$ corresponding to eigenvalues
greater than or equal to $1$, and set
$X_\lambda:=Y_\lambda^{\perp_\lambda}$.
Then $\dim Y_\lambda\leq|\Omega|$ and
\[
 Q_\lambda(y)\leq0,\qquad \forall y\in Y_\lambda.
\]
Since $S$ is nonnegative and has finite rank, the spectral theorem gives
\[
 \theta_\lambda:=\|S|_{X_\lambda}\|_\lambda<1.
\]
Consequently, for any $x\in X_\lambda$,
\begin{align*}
 Q_\lambda(x)
 &=\|x\|_\lambda^2-(Sx,x)_\lambda\\
 &\geq(1-\theta_\lambda)\|x\|_\lambda^2\\
 &\geq(1-\theta_\lambda)\min\{1,\lambda\}\|x\|_H^2.
\end{align*}
Moreover, since $S(Y_\lambda)\subseteq Y_\lambda$, we obtain
\[
 B_\lambda(x,y)=(x,y)_\lambda-(x,Sy)_\lambda=0,
 \qquad \forall x\in X_\lambda,\quad y\in Y_\lambda.
\]
In particular, if $Q_\lambda$ is strictly positive on
$H\setminus\{0\}$, then $Y_\lambda=\{0\}$ and hence
$X_\lambda=H$, which yields \eqref{eq:coercive}.
\end{proof}

\begin{proof}[Proof of Theorem~\ref{thm:threshold}]
Taking $\chi_z$ with $z\in\Omega$ as a test function in the
definition of $\lambda_*$, we obtain
\[
 0\leq\lambda_*\leq\min_{z\in\Omega}
 \frac{\displaystyle\sum_{y\sim z}\omega_{zy}}
 {\mu(z)A^-(z)}<+\infty.
\]

We first show that $\lambda_*>0$ if and only if \eqref{eq:mass} holds.
If
$\intV A^+\dd<\intV A^-\dd$, then $\mathbf{1}\in H$
and $\mathcal E(\mathbf{1})=0$, which implies $\lambda_*=0$.
If $\intV A^+\dd=\intV A^-\dd$, fix $z\in\Omega$ and
put $v_t:=\mathbf{1}+t\chi_z$. Then, for any $t>0$,
\[
 0\leq\lambda_*
 \leq\frac{\mathcal E(v_t)}{-\intV Av_t^2\dd}
 =\frac{t^2\mathcal E(\chi_z)}
 {(2t+t^2)\mu(z)A^-(z)}\to0
 \quad\text{as }t\to0^+.
\]

Conversely, suppose that $\intV A^+\dd>\intV A^-\dd$ and
$\lambda_*=0$. By the homogeneity of the Rayleigh quotient,
there exists a sequence $(v_n)\subset H$ such that
\[
 \intV A^-v_n^2\dd=1,\qquad
 \intV A^+v_n^2\dd<1
\]
and
\[
 0\leq\mathcal E(v_n)
 \leq\frac{\mathcal E(v_n)}{-\intV Av_n^2\dd}
 \to0\quad\text{as }n\to+\infty.
\]
Thus $(v_n)$ is bounded in $H$. By Lemma~\ref{lem:anchor}, after
passing to a subsequence we may assume that
\[
 v_n\rightharpoonup v\quad\text{in }H,\qquad
 v_n(x)\to v(x),\quad\forall x\in V.
\]
By Fatou's lemma,
\[
 \mathcal E(v)\leq\liminf_{n\to\infty}\mathcal E(v_n)=0.
\]
Since $G$ is connected, we have $v\equiv c$ for some
$c\in\R$. Using the finiteness of $\Omega$ and Fatou's lemma, we obtain
\[
 c^2\intV A^-\dd=\lim_{n\to\infty}\intV A^-v_n^2\dd=1,\qquad
 c^2\intV A^+\dd\leq\liminf_{n\to\infty}\intV A^+v_n^2\dd\leq1,
\]
which contradicts the assumed strict inequality.

For any $\lambda>\lambda_*$, \eqref{eq:threshold} gives $v\in H$ such that
$Q_\lambda(v)<0$. On the other hand, taking $x\in V$
with $A(x)>0$, we have
\[
 Q_\lambda(\chi_x)
 =\sum_{y\sim x}\omega_{xy}+\lambda\mu(x)A(x)>0.
\]
Thus $Q_\lambda$ is indefinite for every $\lambda>\lambda_*$.

Suppose now that $\lambda_*>0$. By \eqref{eq:threshold},
$Q_{\lambda_*}$ is nonnegative on $H$.
For any $0<\lambda<\lambda_*$, we have
\[
 Q_\lambda(v)
 =\left(1-\frac{\lambda}{\lambda_*}\right)\mathcal E(v)
 +\frac{\lambda}{\lambda_*}Q_{\lambda_*}(v)\geq0,
 \qquad \forall v\in H.
\]
If $Q_\lambda(v)=0$, then $\mathcal E(v)=0$ and
$\intV Av^2\dd=0$. Hence $v$ is constant and
\eqref{eq:mass} yields $v\equiv0$.
It follows from Lemma~\ref{lem:split} that $Q_\lambda$
is coercive on $H$.

We next show that $Q_{\lambda_*}$ is not coercive on $H$.
Otherwise, for some $\delta>0$ and all $t>0$, Lemma~\ref{lem:anchor} gives
\begin{align*}
 Q_{\lambda_*+t}(v)
 &\geq Q_{\lambda_*}(v)-t\intV A^-v^2\dd\\
 &\geq(\delta-Ct)\|v\|_H^2,\qquad \forall v\in H.
\end{align*}
Thus $Q_{\lambda_*+t}$ is still coercive for $t>0$
sufficiently small, a contradiction. This, together with
Lemma~\ref{lem:split}, proves the equivalences in (i).

Finally, since $Q_{\lambda_*}$ is nonnegative but not
coercive, Lemma~\ref{lem:split} yields
\[
 Y_{\lambda_*}
 =\{v\in H:Q_{\lambda_*}(v)=0\}\neq\{0\}.
\]
For any $v\in Y_{\lambda_*}$ and $w\in H$, we have
\[
 0\leq Q_{\lambda_*}(v+tw)
 =2tB_{\lambda_*}(v,w)+t^2Q_{\lambda_*}(w),
 \qquad \forall t\in\R,
\]
which implies $B_{\lambda_*}(v,w)=0$. Consequently,
\[
 Y_{\lambda_*}=\ker(-\Delta+\lambda_*A).
\]
Let $v\in Y_{\lambda_*}\setminus\{0\}$. Since
\[
 0\leq Q_{\lambda_*}(|v|)
 \leq Q_{\lambda_*}(v)=0,
\]
we have $|v|\in Y_{\lambda_*}$. Taking $\chi_x$ as a test
function in the corresponding linear equation, we obtain
\[
 \sum_{y\sim x}\omega_{xy}\big(|v(x)|-|v(y)|\big)
 +\lambda_*\mu(x)A(x)|v(x)|=0.
\]
If $v(x)=0$ for some $x\in V$, then $v(y)=0$ for all
$y\sim x$, and the connectedness of $G$ implies
$v\equiv0$, a contradiction. Hence $|v|>0$ on $V$.
It follows that the evaluation map at any fixed vertex
is injective on $Y_{\lambda_*}$, and thus
$\dim Y_{\lambda_*}=1$.

Since $A\not\equiv0$, $|v|$ is nonconstant and hence
\[
 -\intV Av^2\dd
 =\frac{\mathcal E(|v|)}{\lambda_*}>0.
\]
With $\phi_*:=|v|/\big(-\intV Av^2\dd\big)^{1/2}$, we have
\[
 \intV A\phi_*^2\dd=-1,\qquad
 \mathcal E(\phi_*)=\lambda_*,
\]
which proves \eqref{eq:principal}. Moreover,
\[
 \ker(-\Delta+\lambda_*A)
 =\operatorname{span}\{\phi_*\},
 \qquad \phi_*>0\ \text{on }V.
\]
The coercivity of $Q_\lambda$ for $0<\lambda<\lambda_*$
excludes the existence of any smaller positive eigenvalue.
This completes the proof.
\end{proof}

\begin{remark}
On $\Z$ with unit weights and counting measure, take $1<\alpha<2$,
$A(0):=-M<0$ and $A(n):=(1+|n|^\alpha)^{-1}$ for $n\ne0$.
Then $\mathbf1\in H\setminus L^2(\Z)$ and
\[
 \ls>0\quad\Longleftrightarrow\quad M<\sum_{n\ne0}(1+|n|^\alpha)^{-1}.
\]
Thus either case can occur even with just one negative vertex.
\end{remark}

\section{Ground states for all positive parameters}\label{sec:ground}

Throughout this section we impose the assumptions of
Theorem~\ref{thm:main}. For $v\in H\setminus\{0\}$ and $t>0$,
\begin{equation}\label{eq:ray}
 \frac1t\frac{d}{dt}J_\lambda(tv)
      =Q_\lambda(v)-\intV h(tv)v^2\dn .
\end{equation}
The integral increases strictly from zero to infinity by
($f_2$)--($f_4$). Indeed, the limit at zero follows from ($f_4$)
and Lemma~\ref{lem:embed}. For the limit at infinity, it suffices
to consider one vertex where $v$ does not vanish. Thus the ray
through $v$ meets $\Neh$ if and only if $Q_\lambda(v)>0$, in which
case the intersection is the unique maximizer of $J_\lambda$ along the ray.

To allow for the nonpositive directions, we use the generalized
Nehari method \cite{SW}. Fix $\lambda>0$ and a closed direct sum
$H=X\oplus Y$ such that for some $\gamma>0$,
\begin{equation}\label{eq:conesplit}
 \dim Y<\infty,\quad Q_\lambda(y)\le0\ (y\in Y),\qquad
 Q_\lambda(x)\ge\gamma\norm{x}_H^2\ (x\in X).
\end{equation}
Lemma~\ref{lem:split} gives such a decomposition. We do not require
$X$ and $Y$ to be $B_\lambda$-orthogonal. This allows us to keep them
fixed in the proof of Theorem~\ref{thm:jump}. For $e\in X\setminus\{0\}$, set
\[
 M_\lambda(e):=\sup_{t\ge0,\,y\in Y}J_\lambda(te+y).
\]

\begin{lemma}\label{lem:max}
Assume \eqref{eq:conesplit}. We suppress the dependence of $(t_e,y_e)$ on $\lambda$.

\begin{itemize}

\item[(i)] For any $e\in X\setminus\{0\}$, there exists
a pair $(t_e,y_e)\in(0,+\infty)\times Y$ such that
\[
 M_\lambda(e)=J_\lambda(t_e e+y_e)
 =\max_{\substack{t\geq0\\y\in Y}}J_\lambda(te+y).
\]
Moreover,
\[
 \inf_{e\in X\setminus\{0\}}M_\lambda(e)>0.
\]

\item[(ii)] For any $e\in X\setminus\{0\}$, the pair
$(t_e,y_e)$ is the unique critical point of the function
\[
 (t,y)\mapsto J_\lambda(te+y)
\]
in $(0,+\infty)\times Y$.

\item[(iii)] For fixed subspaces $X$ and $Y$, the mappings
\[
 (\lambda,e)\mapsto(t_e,y_e)
 \qquad\text{and}\qquad
 (\lambda,e)\mapsto M_\lambda(e)
\]
are continuous as long as \eqref{eq:conesplit} holds.

\end{itemize}
\end{lemma}
\begin{proof}
For simplicity, write $J:=J_\lambda$ and $Q:=Q_\lambda$.

\medskip
\noindent\textit{(i)}
By ($f_4$), Lemma~\ref{lem:embed} and \eqref{eq:conesplit},
we have
\[
 J(x)\geq\frac12(\gamma-C\varepsilon)\|x\|_H^2
 -C_\varepsilon\|x\|_H^p,\qquad \forall x\in X.
\]
Choosing first $\varepsilon>0$ and then $\rho>0$ sufficiently
small, we obtain
\[
 M_\lambda(e)\geq
 \inf_{\substack{x\in X\\\|x\|_H=\rho}}J(x)\geq a>0,
 \qquad \forall e\in X\setminus\{0\}.
\]

We next claim that, for any $\lambda_n\to\lambda$ and
$e_n\to e\neq0$ in $X$,
\[
 J_{\lambda_n}(t_ne_n+y_n)\to-\infty
 \quad\text{as }t_n+\|y_n\|_H\to+\infty,
\]
where $t_n\geq0$ and $y_n\in Y$.
Indeed, put
\[
 r_n:=(t_n^2+\|y_n\|_H^2)^{1/2}.
\]
Since $Y$ is finite-dimensional, we may pass to a subsequence such that
\[
 \frac{t_n}{r_n}\to t,\qquad
 \frac{y_n}{r_n}\to y,\qquad
 t^2+\|y\|_H^2=1.
\]
Consequently,
\[
 z_n:=\frac{t_ne_n+y_n}{r_n}\to z:=te+y
 \quad\text{in }H.
\]
Since $e\neq0$ and $X\cap Y=\{0\}$, we have $z\neq0$.
Choose $b\in V$ such that $z(b)\neq0$. By
Lemma~\ref{lem:anchor}, $z_n(b)\to z(b)\neq0$.
Recalling that $F(s)/s^2\to+\infty$ as $|s|\to+\infty$,
we obtain
\[
 \frac{J_{\lambda_n}(r_nz_n)}{r_n^2}
 \leq\frac12Q_{\lambda_n}(z_n)
 -\mu(b)K(b)\frac{F(r_nz_n(b))}{r_n^2z_n(b)^2}z_n(b)^2
 \to-\infty.
\]
Since the above argument applies to every subsequence,
the claim follows.

In particular, taking $\lambda_n=\lambda$ and $e_n=e$,
we have
\[
 J(te+y)\to-\infty\quad\text{as }t+\|y\|_H\to+\infty.
\]
Thus, since $\R e\oplus Y$ is finite-dimensional,
$M_\lambda(e)$ is attained at some $(t_e,y_e)$.
Moreover, $t_e>0$ since $J|_Y\leq0$.

\medskip
\noindent\textit{(ii)}
Let $(t_0,y_0)\in(0,+\infty)\times Y$ be any critical
point of the function $(t,y)\mapsto J(te+y)$ and put
$u:=t_0e+y_0$. Then
\[
 J'(u)[e]=0,\qquad J'(u)[v]=0,\quad\forall v\in Y.
\]
In particular,
\[
 Q(u)=\intV f(u)u\dn,\qquad
 B_\lambda(u,v)=\intV f(u)v\dn,\quad\forall v\in Y.
\]
Notice that, for any $t\geq0$ and $y\in Y$,
\[
 te+y=\frac{t}{t_0}u+
 \left(y-\frac{t}{t_0}y_0\right).
\]
Thus it suffices to show that
\[
 J(u)>J(\tau u+v),\qquad
 \forall\,(\tau,v)\in
 ([0,+\infty)\times Y)\setminus\{(1,0)\}.
\]

By the above identities, we have
\begin{align*}
 J(u)-J(\tau u+v)
 &=\frac{1-\tau^2}{2}Q(u)-\tau B_\lambda(u,v)
 -\frac12Q(v)\\
 &\quad+\intV\big[F(\tau u+v)-F(u)\big]\dn\\
 &=-\frac12Q(v)+\intV\bigg[F(\tau u+v)-F(u)\\
 &\qquad+\frac{1-\tau^2}{2}f(u)u
 -\tau f(u)v\bigg]\dn.
\end{align*}
Consequently,
\begin{equation}\label{eq:difference}
 J(u)-J(\tau u+v)
 =-\frac12Q(v)+\intV D_\tau(u,\tau u+v)\dn,
\end{equation}
where
\[
 D_\tau(s,b):=F(b)-F(s)
 +\frac{1+\tau^2}{2}sf(s)-\tau f(s)b.
\]

We claim that $D_\tau(s,b)\geq0$ for all $s,b\in\R$
and $\tau\geq0$. Indeed, if $s\neq0$ and $sb\geq0$,
put $r:=b/s$. Using \eqref{eq:Fh}, we obtain
\begin{align*}
 D_\tau(s,b)
 &=F(b)-F(s)-\frac12(b^2-s^2)h(s)
   +\frac12h(s)(b-\tau s)^2\\
 &=s^2\int_1^r th(ts)\,dt
   -\frac12(r^2-1)s^2h(s)
   +\frac12h(s)(b-\tau s)^2\\
 &=s^2\int_1^r t\big(h(ts)-h(s)\big)\,dt
   +\frac12h(s)(b-\tau s)^2\\
 &\geq0,
\end{align*}
where the last inequality follows from ($f_3$).
Moreover, equality holds if and only if $r=\tau=1$.
If $sb<0$, then
\[
 D_\tau(s,b)\geq\frac12sf(s)-F(s)>0.
\]
Finally, if $s=0$, then $D_\tau(0,b)=F(b)\geq0$,
with equality if and only if $b=0$.

Since $Q(v)\leq0$ and $K(x)>0$ for all $x\in V$,
it follows from \eqref{eq:difference} that
\[
 J(u)\geq J(\tau u+v).
\]
If equality holds, then
\[
 D_\tau(u(x),\tau u(x)+v(x))=0,\qquad\forall x\in V.
\]
Since $u\neq0$, the above equality conditions yield
$\tau=1$ and $v\equiv0$. Thus every interior critical
point is the unique global maximizer.
In view of (i), we conclude that $(t_e,y_e)$ is the
unique critical point in $(0,+\infty)\times Y$.

\medskip
\noindent\textit{(iii)}
Let $\lambda_n\to\lambda$ and $e_n\to e\neq0$ in $X$,
and denote by $(t_n,y_n)$ the corresponding maximizing
pairs. By the estimate at infinity established in (i),
$(t_n,y_n)$ is bounded. Passing to a subsequence, we may
assume that $(t_n,y_n)\to(t_0,y_0)$.
For each $t\geq0$ and $y\in Y$, continuity gives
\[
 J_\lambda(t_0e+y_0)
 =\lim_n J_{\lambda_n}(t_ne_n+y_n)
 \geq\lim_n J_{\lambda_n}(te_n+y)
 =J_\lambda(te+y).
\]
Thus $(t_0,y_0)$ maximizes $J_\lambda(te+y)$ and hence
$(t_0,y_0)=(t_e,y_e)$ by (i) and (ii). Since every convergent
subsequence has this limit, the whole sequence converges and
$M_{\lambda_n}(e_n)\to M_\lambda(e)$.
This completes the proof.
\end{proof}

\begin{proposition}\label{prop:ground}
For each decomposition satisfying \eqref{eq:conesplit},
\begin{equation}\label{eq:minimax}
 m_\lambda=\min_{e\in X\setminus\{0\}} M_\lambda(e)
 =\min_{e\in X\setminus\{0\}}\ \max_{t\ge0,\,y\in Y}J_\lambda(te+y)>0.
\end{equation}
If $e$ minimizes $M_\lambda$, then $t_e e+y_e$ is a ground state.
\end{proposition}
\begin{proof}
Put $m:=\inf_{e\in X\setminus\{0\}} M_\lambda(e)>0$. Since
$M_\lambda(se)=M_\lambda(e)$ for $s>0$, take $e_n\in X$ with
$Q_\lambda(e_n)=1$ and $M_\lambda(e_n)\to m$. By \eqref{eq:conesplit},
$e_n\rightharpoonup e$ in $X$ up to a subsequence. If $e=0$, then
for every $T>0$, Lemma~\ref{lem:nonlin} gives
\[
 m+o(1)\ge J_\lambda(Te_n)=T^2/2-I(Te_n)\to T^2/2 ,
\]
which is impossible. Thus $e\ne0$. For fixed $t\ge0$, $y\in Y$,
$B_\lambda(e_n,y)\to B_\lambda(e,y)$ and $Q_\lambda|_X$ is
weakly lower semicontinuous. Hence, by Lemma~\ref{lem:nonlin},
\begin{align*}
 J_\lambda(te+y)&=\tfrac12 t^2 Q_\lambda(e)+t B_\lambda(e,y)
                +\tfrac12 Q_\lambda(y)-I(te+y)\\
 &\le\liminf_n J_\lambda(te_n+y)\le m .
\end{align*}
Taking the maximum yields $M_\lambda(e)=m$.

Let $u:=t_e e+y_e$ and $\varphi\in X$. Denote by $(t_s,y_s)$
the maximizing pair for $e+s\varphi$. By Lemma~\ref{lem:max},
$(t_s,y_s)\to(t_e,y_e)$ as $s\to0$. Therefore
\begin{align*}
 0&\le M_\lambda(e+s\varphi)-M_\lambda(e)\\
 &\le J_\lambda(t_s(e+s\varphi)+y_s)-J_\lambda(t_s e+y_s)\\
 &=s t_s\int_0^1 J_\lambda'(t_s e+y_s+\theta s t_s\varphi)[\varphi]\,d\theta\\
 &=s t_e J_\lambda'(u)[\varphi]+o(|s|).
\end{align*}
Taking both signs of $s$ gives $J_\lambda'(u)|_X=0$.
Maximality along $Y$ gives $J_\lambda'(u)|_Y=0$, so $u$ is a
nonzero critical point. Conversely, if $w=x+y\ne0$ is any critical
point, $Q_\lambda(w)=\intV f(w)w\dn>0$ implies $x\ne0$.
Then $(1,y)$ is an interior critical point for the direction $x$.
By Lemma~\ref{lem:max}, $J_\lambda(w)=M_\lambda(x)\ge m$.
\end{proof}

\begin{proof}[Proof of Theorem~\ref{thm:main}]
Take $X:=X_\lambda$, $Y:=Y_\lambda$ from Lemma~\ref{lem:split}.
Proposition~\ref{prop:ground} gives a ground state for every $\lambda>0$.
For $0<\lambda<\ls$, $Y=\{0\}$. By \eqref{eq:ray} and
\eqref{eq:minimax}, $d_\lambda=m_\lambda$ and every minimizer on
$\Neh$ is a ground state.

Let $\lambda\ge\ls$ with $\lambda>0$. Choose $x\in X$ with
$Q_\lambda(x)=1$. If $\lambda=\ls$, put $z_n:=\phi_*+x/n$.
If $\lambda>\ls$, choose $y\in Y$ with $Q_\lambda(y)=-1$
and put $z_n:=(1+1/n)x+y$. By \eqref{eq:split},
\[
 z_n\to z\ne0,\qquad Q_\lambda(z_n)=
 \begin{cases}
 n^{-2},&\lambda=\ls>0,\\
 2/n+n^{-2},&\lambda>\ls .
 \end{cases}
\]
By \eqref{eq:ray}, there exists $t_n>0$ such that $t_nz_n\in\Neh$.
Fix $b\in V$ with $z(b)\ne0$. For all sufficiently large $n$,
\[
 0\le h(t_nz_n(b))\le\frac{Q_\lambda(z_n)}{\mu(b)K(b)z_n(b)^2}\to0 .
\]
It follows from ($f_3$) that $t_n\to0$. On the other hand,
\[
 J_\lambda(v)=\intV\big(\tfrac12 f(v)v-F(v)\big)\dn>0
 \qquad(v\in\Neh).
\]
Since $0<J_\lambda(t_nz_n)\le t_n^2 Q_\lambda(z_n)/2\to0$,
$d_\lambda=0$ and the infimum is not attained.
\end{proof}

\section{Sign of ground states and the jump in energy}\label{sec:sign}

Throughout this section we impose the assumptions of Theorem~\ref{thm:main}.
For $u\in H$, write $u^+:=\max\{u,0\}$ and $u^-:=\min\{u,0\}$, so $u=u^++u^-$.
The two parts have disjoint supports but may interact across an edge.

\begin{lemma}\label{lem:trunc}
The mappings $u\mapsto u^\pm$ are continuous from $H$ to $H$,
$\norm{u^\pm}_H\le\norm u_H$, and
\begin{equation}\label{eq:cross}
 B_\lambda(u^+,u^-)=-\sum_{\{x,y\}\in E}\omega_{xy}
 \big(u^+(x)u^-(y)+u^+(y)u^-(x)\big)\ge0 .
\end{equation}
\end{lemma}
\begin{proof}
Orient each edge $e=\{x,y\}$ and write
$D_eu:=\sqrt{\omega_{xy}}(u(x)-u(y))$. The truncations are
$1$-Lipschitz and vanish at zero. Thus $|D_eu^\pm|\le|D_eu|$
and $\norm{u^\pm}_H\le\norm u_H$. If $u_n\to u$ in $H$, then
\[
 \intV A^+|u_n^\pm-u^\pm|^2\dd\le\intV A^+|u_n-u|^2\dd\to0 .
\]
On every finite set of edges $S$, $D_eu_n^\pm\to D_eu^\pm$ by
\eqref{eq:anchor}. Since $|D_e(u_n^\pm-u^\pm)|\le
 |D_e(u_n-u)|+2|D_eu|$, we get
\[
 \limsup_n\E(u_n^\pm-u^\pm)\le8\sum_{e\notin S}|D_eu|^2\to0
 \quad(S\uparrow E).
\]
Expanding $\sum_e D_eu^+D_eu^-$ and using $u^+u^-=0$ gives
\eqref{eq:cross}.
\end{proof}

\subsection{Least-energy sign-changing solutions}
Throughout this subsection, assume $0<\lambda<\ls$. Set
\[
 \mathcal M_\lambda:=\{u\in H:u^\pm\ne0,\
 J_\lambda'(u)[u^+]=J_\lambda'(u)[u^-]=0\}.
\]
For a sign-changing function $u\in H$, put $v:=u^+$ and $w:=u^-$.
Write $q_+:=Q_\lambda(v)$, $q_-:=Q_\lambda(w)$ and $C:=B_\lambda(v,w)$.
By \eqref{eq:coercive} and \eqref{eq:cross}, $q_\pm>0$ and $C\ge0$.
For $s,t\ge0$,
\begin{equation}\label{eq:nodalfiber}
 \Phi(s,t):=J_\lambda(sv+tw)=J_\lambda(sv)+J_\lambda(tw)+stC .
\end{equation}

\begin{lemma}\label{lem:nodalfiber}
There is a unique pair $(s,t)\in(0,\infty)^2$ for which
$sv+tw\in\mathcal M_\lambda$. It is the unique maximizer
of $\Phi$ on $[0,\infty)^2$.
\end{lemma}
\begin{proof}
Fix $x,y$ with $v(x)>0$ and $w(y)<0$. Since $2st\le s^2+t^2$,
\begin{align*}
 \Phi(s,t)&\le\tfrac12(q_++C)s^2-\mu(x)K(x)F(sv(x))\\
 &\quad+\tfrac12(q_-+C)t^2-\mu(y)K(y)F(tw(y)).
\end{align*}
The two expressions on the right are bounded above and tend to
$-\infty$ as their respective variables tend to infinity. Thus
$\Phi$ attains its maximum. For $\tau>0$ small,
\[
 \Phi(s,\tau)-\Phi(s,0)=s\tau C+\tfrac12\tau^2q_--o(\tau^2)>0
\]
by ($f_4$), and similarly on the other axis. Hence the maximum
is interior. With $z:=sv+tw$,
\[
 s\Phi_s=J_\lambda'(z)[z^+],\qquad t\Phi_t=J_\lambda'(z)[z^-].
\]
Rescaling $v,w$, we may take any interior critical point to be
$(1,1)$. Then
\begin{equation}\label{eq:nodalconstraints}
 q_++C=\intV h(v)v^2\dn,\qquad q_-+C=\intV h(w)w^2\dn .
\end{equation}
By \eqref{eq:nodalfiber} and \eqref{eq:nodalconstraints},
\begin{align*}
 \Phi(1,1)-\Phi(s,t)
 &=\tfrac C2(s-t)^2+\intV\big(R(s,v)+R(t,w)\big)\dn,\\
 R(s,\xi)&:=F(s\xi)-F(\xi)-\tfrac12(s^2-1)f(\xi)\xi\\
 &=\xi^2\int_1^s r\big(h(r\xi)-h(\xi)\big)\,dr .
\end{align*}
For $\xi\ne0$ and $s\ge0$ with $s\ne1$, $R(s,\xi)>0$ by ($f_3$).
This proves strict maximality even when $C=0$.
\end{proof}

\begin{lemma}\label{lem:nodalattain}
For $0<\lambda<\ls$, the infimum
$c_\lambda:=\inf_{\mathcal M_\lambda}J_\lambda$ is attained.
\end{lemma}
\begin{proof}
Applying Lemma~\ref{lem:nodalfiber} to $\chi_x-\chi_y$, $x\ne y$,
gives $\mathcal M_\lambda\ne\varnothing$. Take
$u_n\in\mathcal M_\lambda$ with $J_\lambda(u_n)\to c_\lambda$.
Normalize the two parts separately by setting
\[
 v_n:=\frac{u_n^+}{\sqrt{Q_\lambda(u_n^+)}},\qquad
 w_n:=\frac{u_n^-}{\sqrt{Q_\lambda(u_n^-)}} .
\]
By \eqref{eq:coercive}, after passing to a subsequence we may assume $v_n\rightharpoonup v$ and
$w_n\rightharpoonup w$ in $H$. Pointwise convergence gives
$v\ge0$, $w\le0$, $vw=0$. Lemma~\ref{lem:nodalfiber} yields
\[
 J_\lambda(u_n)=\max_{s,t\ge0}J_\lambda(sv_n+tw_n).
\]
If $v=0$, then for every $T>0$,
\[
 c_\lambda+o(1)\ge J_\lambda(Tv_n)=T^2/2-I(Tv_n)\to T^2/2
\]
by Lemma~\ref{lem:nonlin}, a contradiction. Thus $v\ne0$ and
similarly $w\ne0$. Choose $s,t>0$ with
$u_*:=sv+tw\in\mathcal M_\lambda$. By the weak lower semicontinuity of
$Q_\lambda$ and Lemma~\ref{lem:nonlin},
\[
 c_\lambda\le J_\lambda(u_*)\le\liminf_n J_\lambda(sv_n+tw_n)
 \le\lim_n J_\lambda(u_n)=c_\lambda.\qedhere
\]
\end{proof}

\begin{lemma}\label{lem:nodalcritical}
Every minimizer on $\mathcal M_\lambda$ is a critical point
of $J_\lambda$ in $H$.
\end{lemma}
\begin{proof}
Let $u_*=v+w$ be such a minimizer with $v:=u_*^+$ and $w:=u_*^-$.
If $J_\lambda'(u_*)\ne0$, choose $\varphi\in H$ with $\norm\varphi_H=1$ and
$\varepsilon,\gamma>0$ such that
\[
 J_\lambda'(z)[\varphi]\ge\gamma
           \qquad\text{whenever }\norm{z-u_*}_H<\varepsilon .
\]
Take $0<a<1<b$ close enough to $1$ that
\[
 \norm{sv+tw-u_*}_H<\varepsilon/2\qquad((s,t)\in D:=[a,b]^2).
\]
Let $\chi:D\to[0,1]$ be continuous, zero on $\partial D$ and equal
to one at $(1,1)$. For $0<\eta<\varepsilon/2$ put
\[
 z(s,t):=sv+tw-\eta\chi(s,t)\varphi .
\]
Fixing vertices where $v>0$ and $w<0$, respectively, we see that
$z(s,t)^\pm\ne0$ throughout $D$ for small $\eta$. By integration
along the segment and Lemma~\ref{lem:nodalfiber},
\[
 J_\lambda(z(s,t))\le\Phi(s,t)-\eta\gamma\chi(s,t)<c_\lambda
 \qquad((s,t)\in D).
\]
Set $\Psi_\pm(s,t):=J_\lambda'(z(s,t))[z(s,t)^\pm]$. Both functions
are continuous by Lemmas~\ref{lem:nonlin} and~\ref{lem:trunc}.
On $\partial D$ we have
\begin{align*}
 s^{-2}\Psi_+(s,t)&=q_++(t/s)C-\intV h(sv)v^2\dn,\\
 t^{-2}\Psi_-(s,t)&=q_-+(s/t)C-\intV h(tw)w^2\dn .
\end{align*}
Since $t/a\ge1\ge t/b$ and $s/a\ge1\ge s/b$, ($f_3$) and
\eqref{eq:nodalconstraints} give
\[
 \Psi_+(a,t)>0>\Psi_+(b,t),\qquad
 \Psi_-(s,a)>0>\Psi_-(s,b).
\]
By the Poincar\'e--Miranda theorem, the two functions have a common
zero in $D$. Indeed, Brouwer's theorem gives a fixed point of
\[
 (s,t)\longmapsto P_D\big(s+\Psi_+(s,t),t+\Psi_-(s,t)\big),
\]
where $P_D$ is the projection onto $D$. The strict signs exclude
boundary fixed points. At an interior fixed point, $\Psi_+(s,t)=\Psi_-(s,t)=0$.
Thus $z(s,t)\in\mathcal M_\lambda$ and $J_\lambda(z(s,t))<c_\lambda$,
a contradiction.
\end{proof}

\subsection{The sign of ground states}

\begin{proof}[Proof of Theorem~\ref{thm:nodal}(i)]
Let $0<\lambda<\ls$. Lemmas~\ref{lem:nodalattain}
and~\ref{lem:nodalcritical} give a sign-changing solution $u_*$ with
$J_\lambda(u_*)=c_\lambda$. Every sign-changing solution belongs
to $\mathcal M_\lambda$ by testing with its two nodal parts.
Thus $u_*$ has least energy among such solutions.

Put $v:=u_*^+$, $w:=u_*^-$. By \eqref{eq:ray}, there are $s,t>0$
with $sv,tw\in\Neh$. Lemma~\ref{lem:nodalfiber} and
Theorem~\ref{thm:main} yield
\[
 c_\lambda=\Phi(1,1)\ge\Phi(s,t)
 =J_\lambda(sv)+J_\lambda(tw)+stB_\lambda(v,w)\ge2m_\lambda .
\]
If equality holds, $sv$ and $tw$ both minimize $J_\lambda$ on
$\Neh$ and hence are weak solutions by the proof of
Theorem~\ref{thm:main}. However, any nonnegative solution $z$
vanishing at $x$ satisfies
\[
 0=-\mu(x)\Delta z(x)=-\sum_{y\sim x}\omega_{xy}z(y),
\]
so connectedness forces $z\equiv0$. This is impossible for $sv$,
which vanishes wherever $w<0$. Hence $c_\lambda>2m_\lambda$.

It follows that no ground state changes sign. The preceding
argument at a zero applies to either sign, proving strict positivity
or strict negativity. If $f$ is odd, $J_\lambda$ is even and $-u$
is a ground state whenever $u$ is.
\end{proof}

\begin{proof}[Proof of Theorem~\ref{thm:nodal}(ii)]
Suppose that $u$ is a nonzero weak solution of one sign. The argument
at a zero in (i) gives $w:=|u|>0$ on $V$. Put $g(x):=K(x)h(u(x))>0$. Multiplying the weak
equation by the constant sign of $u$, we obtain
\[
 B_\lambda(w,\varphi)=\intV gw\varphi\dd\qquad(\varphi\in H).
\]
We apply the discrete Picone identity (cf.\ \cite{KPP}) directly in
$H$. For $v\in H$ and $M,\varepsilon>0$, let
$z:=\max\{-M,\min\{v,M\}\}$ and $\varphi:=z^2/(w+\varepsilon)$.
Then $\varphi\in H$, since $|\varphi|\le M|v|/\varepsilon$ and
\[
 |\varphi(x)-\varphi(y)|\le
 \frac{2M}{\varepsilon}|v(x)-v(y)|
 +\frac{M^2}{\varepsilon^2}|w(x)-w(y)|.
\]
On each edge, use $a,b$ for the two values of $w+\varepsilon$ and
$s,t$ for those of $z$. The identity
\[
 (s-t)^2-(a-b)(s^2/a-t^2/b)=ab(s/a-t/b)^2\ge0
\]
gives
\[
 \intV g\frac{wz^2}{w+\varepsilon}\dd
 \le \E(z)+\lambda\intV A\frac{wz^2}{w+\varepsilon}\dd .
\]
Let $\varepsilon\downarrow0$ and then $M\to\infty$. The left side
converges monotonically. On the right, use $|A|v^2\in L^1(V,d\mu)$
and $|z(x)-z(y)|\le|v(x)-v(y)|$ to apply dominated convergence.
It follows that
\begin{equation}\label{eq:picone}
 Q_\lambda(v)\ge\intV gv^2\dd>0\qquad(v\in H\setminus\{0\}).
\end{equation}
By \eqref{eq:picone} and Theorem~\ref{thm:threshold}(i), $\lambda<\ls$.
Together with Theorem~\ref{thm:main}, this proves (ii).
\end{proof}

\subsection{The jump in the ground-state energy}

\begin{proof}[Proof of Theorem~\ref{thm:jump}]
Assume $\ls>0$ and normalize $\phi_*$ by $\intV A\phi_*^2\dd=-1$.
For $0<\lambda<\ls$, let $s_\lambda\phi_*\in\Neh$. By \eqref{eq:ray},
\[
 \intV h(s_\lambda\phi_*)\phi_*^2\dn
 =Q_\lambda(\phi_*)=\ls-\lambda .
\]
The left side is strictly increasing in $s_\lambda$ and vanishes at
zero. Thus $s_\lambda\to0$ as $\lambda\uparrow\ls$ and
\[
 0<m_\lambda=d_\lambda
 \le J_\lambda(s_\lambda\phi_*)
 \le\tfrac12s_\lambda^2(\ls-\lambda)\to0 .
\]

For the right limit, keep $X:=X_{\ls}$ and $Y:=\R\phi_*$ fixed.
Since $\intV |A|v^2\dd\le C\norm v_H^2$, for $\ls\le\lambda\le\ls+\eta$
with $\eta>0$ small,
\[
 Q_\lambda(x)\ge(\gamma_{\ls}-C\eta)\norm x_H^2
 \ge\tfrac12\gamma_{\ls}\norm x_H^2\quad(x\in X),\qquad
 Q_\lambda(a\phi_*)=a^2(\ls-\lambda)\le0 .
\]
Thus \eqref{eq:conesplit} holds on the whole interval. Take
$e_*\in X\setminus\{0\}$ with $M_{\ls}(e_*)=m_{\ls}$. By
Lemma~\ref{lem:max}(iii) and Proposition~\ref{prop:ground},
\[
 \limsup_{\lambda\downarrow\ls}m_\lambda
 \le\lim_{\lambda\downarrow\ls}M_\lambda(e_*)=m_{\ls}.
\]

Choose $\lambda_n\downarrow\ls$ realizing the limit inferior and
$e_n\in X$ with $Q_{\lambda_n}(e_n)=1$ and
$M_{\lambda_n}(e_n)=m_{\lambda_n}$. By the uniform estimate on $X$,
$e_n\rightharpoonup e$ up to a subsequence. If $e=0$, then
\[
 m_{\lambda_n}\ge J_{\lambda_n}(Te_n)=T^2/2-I(Te_n)\to T^2/2
\]
for every $T>0$, contrary to the upper bound. Thus $e\ne0$.
For fixed $t\ge0$, $y\in Y$, the nonnegativity of $Q_{\ls}$ and
Lemma~\ref{lem:nonlin} give
\[
 J_{\ls}(te+y)\le\liminf_n J_{\ls}(te_n+y)
 =\liminf_n J_{\lambda_n}(te_n+y)\le\liminf_n m_{\lambda_n},
\]
where the equality follows from
$|J_\lambda(v)-J_{\ls}(v)|\le C|\lambda-\ls|\norm v_H^2$.
Taking the maximum gives
$m_{\ls}\le M_{\ls}(e)\le\liminf_{\lambda\downarrow\ls}m_\lambda$.
Since $m_{\ls}>0$ by Theorem~\ref{thm:main}, \eqref{eq:jump} follows.
\end{proof}

\section{Weighted integrability and optimality}\label{sec:decay}

In this section we assume that the weighted vertex degree is bounded, i.e.,
\begin{equation}\label{eq:degree}
 D:=\sup_{x\in V}\frac1{\mu(x)}\sum_{y\sim x}\omega_{xy}<\infty.
\end{equation}

\begin{proof}[Proof of Theorem~\ref{thm:decay}]
Fix $\lambda>0$ and let $u:=u_\lambda\in H$ be a weak solution
of \eqref{eq:main}. Put $r(x):=1+|x|$ and
\[
 b(x):=\lambda A(x)-K(x)h(u(x)).
\]
Then
$-\Delta u+b(x)u=0$.
By ($A_2$) and $\mu(x)\ge\mu_{\min}$, for $|x|$ sufficiently large,
\[
 |u(x)|^2\le\frac{\norm{u}_H^2}{\mu(x)A(x)}
 \le C_u r(x)^\alpha.
\]
By ($f_4$), (K) and ($A_2$),
\[
 \frac{K(x)}{A(x)}
 |h(u(x))|
 \le C_u\big(r(x)^{\alpha-\beta}
               +r(x)^{\alpha p/2-\beta}\big)\to0,
 \qquad |x|\to\infty.
\]
Hence there exist $L_0>0$ and $c_0>0$ such that
\begin{equation}\label{eq:bpositive}
 b(x)\ge c_0 r(x)^{-\alpha}\qquad (|x|>L_0).
\end{equation}

For any fixed $m>0$, define $w_R(x):=\min\{r(x),R\}^m$, $R\ge1$.
Note that $w_R^2u\in H$, since it differs from $R^{2m}u$ only on a finite
set. Similarly, $w_Ru\in H$. Taking $w_R^2u$ as a test function and using
the identity
\begin{align*}
 &(u(x)-u(y))(w_R(x)^2u(x)-w_R(y)^2u(y))\\
 &\qquad=(w_R(x)u(x)-w_R(y)u(y))^2
              -u(x)u(y)(w_R(x)-w_R(y))^2,
\end{align*}
we obtain
\begin{equation}\label{eq:agmon}
 \begin{split}
 \E(w_Ru)&+\sum_{x\in V}\mu(x)b(x)w_R(x)^2u(x)^2\\
 &=\sum_{\{x,y\}\in E}\omega_{xy}u(x)u(y)
        (w_R(x)-w_R(y))^2 .
 \end{split}
\end{equation}
All terms are finite for fixed $R$ since $|b|\le C A$ outside a
finite set, $w_R$ is bounded and its edge differences have finite support.

For $x\sim y$, we have $|r(x)-r(y)|\le1$. If the two truncated radii
$\min\{r(x),R\}$ and $\min\{r(y),R\}$ differ, both lie in
$[r(x)/2,2r(x)]$. Applying the mean value theorem to $s\mapsto s^m$
between these radii gives
\[
 |w_R(x)-w_R(y)|\le C_m\frac{w_R(x)}{r(x)},
\]
uniformly in $R$. The same estimate holds with $y$ in place of $x$.
Thus $|u(x)u(y)|\le(u(x)^2+u(y)^2)/2$ and \eqref{eq:degree} bound
the absolute value of the right-hand side of \eqref{eq:agmon} by
\[
 C_mD\sum_{x\in V}\mu(x)r(x)^{-2}w_R(x)^2u(x)^2.
\]
Here we use $\alpha<2$. Choose $L\ge L_0$ so large that
\[
 \sup_{|x|>L}\frac{C_mD r(x)^{-2}}{c_0 r(x)^{-\alpha}}
 \le \frac{C_mD}{c_0}(1+L)^{\alpha-2}\le\frac12 .
\]
By \eqref{eq:bpositive}, the sum over $|x|>L$ in this bound can be
absorbed into the potential term on the left of \eqref{eq:agmon}.
On the finite ball $B_L$, all terms are bounded
independently of $R$, since $w_R(x)\le r(x)^m$.
Dropping the nonnegative term $\E(w_Ru)$, we deduce that
\[
 \frac{c_0}{2}\sum_{|x|>L}\mu(x)r(x)^{-\alpha}w_R(x)^2u(x)^2
 \le C_{u,m,L}
\]
with $C_{u,m,L}$ independent of $R$.
By Fatou's lemma, letting $R\to\infty$ gives
\[
 \sum_{x\in V}\mu(x)r(x)^{2m-\alpha}|u(x)|^2<\infty.
\]
Choosing $m=(\ell+\alpha)/2$ proves the weighted estimate
for every $\ell\geq0$. In particular, $u\in L^2(V,d\mu)$.
For $k>0$, take $\ell=2k$. Since $\mu(x)\geq\mu_{\min}>0$,
\[
 \mu_{\min}r(x)^{2k}|u(x)|^2
 \leq \sum_{|y|\geq |x|}\mu(y)r(y)^{2k}|u(y)|^2
 \longrightarrow0\qquad (|x|\to\infty).
\]
\end{proof}

The next example shows that $\alpha<2$ is sharp for
Theorem~\ref{thm:decay}, even if \eqref{eq:coercive} holds and
every vertex has degree two.

\begin{example}\label{ex:endpoint}
For every $\alpha\ge2$, there exist functions $A$ and $K$ on $\Z$
satisfying ($A_1$), ($A_2$) and (K) with $p=4$ such that
\[
 A(n)\sim c_\alpha(1+|n|)^{-\alpha}\quad\text{as } |n|\to\infty,
 \qquad c_\alpha>0.
\]
For $\lambda=1$, \eqref{eq:coercive} holds, yet the equation
$-\Delta u+A(n)u=K(n)u^3$ has a positive weak solution
$u\in H\setminus L^2(\Z)$.
\end{example}
\begin{proof}
Take unit edge weights and counting measure on $\Z$. Put $r_n:=1+|n|$
and define $u:\Z\to\R$ by
\[
 u_n:=u(n)=
 \begin{cases}
    r_n^{-1/2}, &\alpha=2,\\[2pt]
    (1+r_n^{2-\alpha})/2, &\alpha>2 .
 \end{cases}
\]
Since $u_0=1>u_1$, we can choose $0<k<2(1-u_1)$. For $\beta>2\alpha$,
let
\[
 K(n):=k r_n^{-\beta},\qquad
 A(n):=\frac{\Delta u(n)}{u_n}+K(n)u_n^2 .
\]
Then $A(0)=2(u_1-1)+k<0$. For $n\ne0$, the strict convexity of
$s\mapsto s^{-\gamma}$ for $\gamma>0$ gives $\Delta u(n)>0$.
By Taylor's formula,
\[
 (r-1)^{-\gamma}+(r+1)^{-\gamma}-2r^{-\gamma}
 =\gamma(\gamma+1)r^{-\gamma-2}+O(r^{-\gamma-4})
 \quad(r\to\infty).
\]
Taking $\gamma=1/2$ for $\alpha=2$ and $\gamma=\alpha-2$ for
$\alpha>2$, we obtain
\[
 \lim_{|n|\to\infty}r_n^\alpha A(n)=
 \begin{cases}
  3/4,&\alpha=2,\\
  (\alpha-2)(\alpha-1),&\alpha>2.
 \end{cases}
\]
Thus ($A_1$), ($A_2$) and (K) hold. Moreover,
\[
 |u_{n+1}-u_n|^2+A^+(n)u_n^2
 =\begin{cases}
 O(r_n^{-3}),&\alpha=2,\\
 O(r_n^{2-2\alpha}+r_n^{-\alpha}),&\alpha>2 .
 \end{cases}
\]
It follows that $u\in H$. However, $\sum_n u_n^2=\infty$ since
$u_n^2=r_n^{-1}$ for $\alpha=2$ and $u_n\ge1/2$ for $\alpha>2$.

It remains to check the weak equation for all $\varphi\in H$.
Write $\varphi_n:=\varphi(n)$. For each positive integer $R$, the Cauchy--Schwarz inequality gives
$|\varphi_{\pm R}|\le|\varphi_0|+\sqrt{R\E(\varphi)}$.
Multiplying the pointwise equation by $\varphi_n$ and summing from
$-R$ to $R$ gives
\begin{align*}
 &\sum_{n=-R}^{R-1}(u_{n+1}-u_n)(\varphi_{n+1}-\varphi_n)
   +\sum_{n=-R}^{R}(A(n)u_n-K(n)u_n^3)\varphi_n\\
 &\qquad=(u_{R+1}-u_R)(\varphi_R+\varphi_{-R}).
\end{align*}
The right side tends to zero, since $u_{R+1}-u_R$ is
$O(R^{-3/2})$ for $\alpha=2$ and $O(R^{1-\alpha})$ for $\alpha>2$.
The sums on the left converge absolutely by the Cauchy--Schwarz
and H\"older inequalities and Lemma~\ref{lem:embed}. Thus $u$ is a
positive weak solution. Theorem~\ref{thm:nodal}(ii) gives $1<\ls$,
so \eqref{eq:coercive} holds at $\lambda=1$ by Theorem~\ref{thm:threshold}(i).
\end{proof}

\medskip
\noindent\textbf{Acknowledgments.}
Tingjian Luo is supported by the National Natural Science Foundation
of China (Grant No.~11501137) and the Guangdong Basic and Applied
Basic Research Foundation (Grant No.~2025A1515012282).
Zhan Zhou is supported by the National Natural Science Foundation
of China (Grant No.~12371184). The authors acknowledge the use of ChatGPT in developing
and checking mathematical arguments and in preparing the manuscript.

\clearpage
\begingroup
\makeatletter
\renewcommand{\@biblabel}[1]{#1.}
\makeatother

\endgroup

\end{document}